\documentclass[twoside,12pt,a4paper]{article}
\usepackage[T1]{fontenc}
\usepackage[utf8]{inputenc}
\usepackage{lmodern}
\usepackage{amsmath,amssymb,amsthm,mathtools}
\usepackage{microtype}
\usepackage[top=2cm,bottom=2.5cm,left=2.5cm,right=2.5cm]{geometry}
\usepackage{enumitem}
\usepackage{url}
\usepackage{needspace}
\usepackage{xcolor}
\usepackage{xcolor}
\usepackage[
    colorlinks=true,
    linkcolor=blue,     % 定理、引理、公式、章节等引用编号
    citecolor=blue,     % 参考文献引用
    urlcolor=blue,      % 网址链接
    filecolor=blue      % 文件链接
]{hyperref}
\hypersetup{pdftitle={One-sided density and infinite product sets in countable groups},pdfauthor={Yaping Mao}}
\setlist[enumerate]{label=\textup{(\roman*)},leftmargin=2.1em,
  topsep=5pt plus 1pt minus 1pt,itemsep=3pt,parsep=0pt}
\numberwithin{equation}{section}

\newtheorem{theorem}{Theorem}[section]
\newtheorem{proposition}[theorem]{Proposition}
\newtheorem{lemma}[theorem]{Lemma}
\newtheorem{corollary}[theorem]{Corollary}
\newtheorem{knownresult}{Theorem}

\theoremstyle{definition}
\newtheorem{problem}{Problem}

\theoremstyle{remark}
\newtheorem{remark}[theorem]{Remark}
\newcommand{\N}{\mathbb N}
\newcommand{\Z}{\mathbb Z}
\newcommand{\FC}{\operatorname{FC}}
\newcommand{\FP}{\operatorname{FP}}
\newcommand{\FS}{\operatorname{FS}}
\newcommand{\PL}{\mathcal P_{\mathrm L}}
\newcommand{\PR}{\mathcal P_{\mathrm R}}
\newcommand{\sd}{\mathbin{\triangle}}
\newcommand{\dens}{\overline d}
\newcommand{\id}{e}
\newcommand{\Cl}{\operatorname{Cl}}
\newcommand{\doi}[1]{\href{https://doi.org/#1}{\nolinkurl{#1}}}

\title{\textbf{One-sided density and infinite product sets\\
in countable groups}}
\author{Jinfeng Liu\thanks{School of Mathematics and Statistics, Zhengzhou University, Zhengzhou 450001, China. Email: \texttt{ljf@zzu.edu.cn}.}
\and Yaping Mao\thanks{Corresponding author: Academy of Plateau Science and Sustainability,
and School of Mathematics and Statistics, Qinghai Normal University,
Xining, Qinghai 810008, China.
\texttt{yapingmao@outlook.com}, \texttt{myp@qhnu.edu.cn}}}
\date{}

\begin{document}
\maketitle

\begin{abstract}

Let $G$ be a countably infinite amenable group. In their 2019 work on Erd\H{o}s's sumset conjecture, Moreira, Richter and Robertson
proved that every subset of \(G\) with positive upper density along
a two-sided F{\o}lner sequence contains an infinite product set
\(BC=\{bc:b\in B,\,c\in C\}\), where \(B\) and \(C\) are infinite
subsets of \(G\).
They asked whether the same holds for one-sided F{\o}lner
sequences. We answer this question affirmatively if and only
if the FC-centre $\FC(G)$, consisting of all elements with
finite conjugacy classes, has finite index in $G$.
When $[G:\FC(G)]=\infty$, we construct a set of density one
along an increasing exhaustive left F{\o}lner sequence that
contains no infinite product set. For finitely generated
groups, the finite-index condition is equivalent to virtual
abelianness.
We also establish the same criterion for right-thick sets
without assuming amenability. We show that every right-thick subset of a countably infinite
group \(G\) contains an infinite product set if and only if
\([G:\FC(G)]<\infty\).  In this case,
every right-thick set contains all nonempty finite products
of a pairwise commuting sequence in $\FC(G)$ whose finite
subset products are pairwise distinct.

\end{abstract}

\section{Introduction}

The Erd\H{o}s sumset conjecture~\cite{MRR}
asserts that if \(A\subseteq\mathbb{N}=\{1,2,\ldots\}\) has positive upper Banach
asymptotic density, that is,
\[
    \overline{d}_\mathbb{N}(A)
    :=\limsup_{N\to\infty}
    \frac{|A\cap\{1,\ldots,N\}|}{N}>0,
\]
then there exist infinite sets \(B,C\subseteq\mathbb{N}\)
such that $B+C=\{b+c:b\in B,\ c\in C\}\subseteq A.$
Nathanson~\cite{Nathanson} proved that \(B\) can be chosen to have positive upper Banach density
and \(C\) to have any prescribed finite cardinality. Di Nasso et al.~\cite{DN} later showed that
both \(B\) and \(C\) can be taken to be infinite if the upper Banach density of \(A\) exceeds \(1/2\).
In 2019, Moreira et al.~\cite{MRR}
settled the conjecture by showing that positive upper
Banach density alone suffices. Kra et al.~\cite{KMRR}
proved that, for every positive integer \(k\), any set
\(A\subseteq\N\) of positive upper Banach density contains
a sumset \(B_1+\cdots+B_k\), where \(B_1,\ldots,B_k\)
are infinite subsets of \(\N\). Host~\cite{Host} subsequently gave a shorter
proof.

\subsection{Product sets and density in groups}
\label{subsec:density-groups}

We now turn to the analogous problem in groups.
For subsets \(B,C\) of a group \(G\), write $ BC=\{bc:b\in B,\ c\in C\}.$
We call \(BC\) an \emph{infinite product set} if both
\(B\) and \(C\) are infinite.
In the nonabelian setting, two issues arise naturally.
First, we must specify whether density is measured along
a left, right, or two-sided F{\o}lner sequence.
Second, since \(BC\) and \(CB\) need not coincide, we may
ask whether a set \(A\subseteq G\) contains \(BC\) alone
or both \(BC\) and \(CB\) for the same pair of infinite
sets \(B\) and \(C\).

Unless otherwise stated, \(G\) denotes a countably infinite
discrete group with identity element \(\id\). A sequence \(\Phi=(\Phi_n)_{n\geq 1}\) of finite nonempty
subsets of \(G\) is called a \emph{left F{\o}lner sequence} if
\begin{equation}\label{eq:left-folner}
    \lim_{n\to\infty}
    \frac{|g\Phi_n\sd\Phi_n|}{|\Phi_n|}=0
    \qquad\text{for every }g\in G,
\end{equation}
where \(\sd\) denotes the symmetric difference.
Similarly, \(\Phi\) is called a \emph{right F{\o}lner sequence}
if \eqref{eq:left-folner} holds with \(\Phi_n g\) in place of
\(g\Phi_n\). A sequence is called
a \emph{two-sided F{\o}lner sequence} if it it satisfies both
conditions. We call \(G\) \emph{amenable} if it admits a left
F{\o}lner sequence.  For $A\subseteq G$ and a sequence $\Phi=(\Phi_n)_{n\geq1}$
of nonempty finite subsets of $G$, define \emph{ the upper and lower
densities of $A$ along $\Phi$} by
\[
 \dens_\Phi(A)=\limsup_{n\to\infty}
 \frac{|A\cap\Phi_n|}{|\Phi_n|},
 \qquad
 \underline{d}_\Phi(A)=\liminf_{n\to\infty}
 \frac{|A\cap\Phi_n|}{|\Phi_n|},
\]
respectively. If they coincide, we denote their common value
by $d_\Phi(A)$.

For an amenable group $G$, define the \emph{left and right upper Banach
densities} of $A$ by
\[
 d^*_{\mathrm{L},G}(A)=\sup_\Phi\dens_\Phi(A),
 \qquad
 d^*_{\mathrm{R},G}(A)=\sup_\Psi\dens_\Psi(A),
\]
where the suprema range over all left and right F{\o}lner
sequences in $G$, respectively. For abelian $G$, the left and right upper Banach
densities coincide, and we denote their common value by
$d_G^*(A)$. Following Charamaras and
Mountakis~\cite[Definition~1.3]{CM}, we say that $A$ has
\emph{positive upper Banach density} if $\dens_\Phi(A)>0$
for some two-sided F{\o}lner sequence $\Phi$.

\subsection{Two questions on infinite product sets}
\label{subsec:questions}

Moreira, Richter and Robertson proved the following extension of their sumset theorem
to countable amenable groups.

\begin{knownresult}[Moreira, Richter and Robertson, {\cite{MRR}}]\label{thm:mrr}
Let \(\Phi\) be a two-sided F{\o}lner sequence in a countably infinite
group \(G\). If \(A\subseteq G\) and \(\dens_\Phi(A)>0\), then
there are infinite sets \(B,C\subseteq G\) such that \(BC\subseteq A\).
\end{knownresult}

The proof of Theorem~\ref{thm:mrr} relies on both the left
and right F{\o}lner conditions. This led Moreira, Richter
and Robertson to ask the following question.

\begin{problem}[Moreira, Richter and Robertson, {\cite{MRR}}]\label{prob:one-sided}
Let \(G\) be a countably infinite amenable group. Determine whether
every \(A\subseteq G\) with \(\dens_\Phi(A)>0\) contains an infinite
product set when \(\Phi\) is a left F{\o}lner sequence, and whether
the same assertion holds for right F{\o}lner sequences.
\end{problem}

Kra, Moreira, Richter and Robertson
also raised this question, asking whether either the left
or the right F{\o}lner condition alone suffices.
They further asked whether the conclusion of
Theorem~\ref{thm:mrr} can be strengthened under the
original two-sided F{\o}lner assumption.

\begin{problem}[Kra, Moreira, Richter and Robertson {\cite{KMRR}}]\label{prob:both}
Let \(\Phi\) be a two-sided F{\o}lner sequence in a countably
infinite amenable group \(G\), and let \(A\subseteq G\) satisfy
\(\dens_\Phi(A)>0\). Determine whether there always exist infinite
sets \(B,C\subseteq G\) such that \(BC\cup CB\subseteq A\).
\end{problem}

If \(G\) is abelian, the left and right F{\o}lner conditions
coincide and \(BC=CB\). Hence both questions have affirmative
answers by Theorem~\ref{thm:mrr}. For further questions concerning infinite product sets in
amenable groups, see \cite{KMRRsurvey}.

\subsection{Main results}
\label{subsec:main-results}

The two answers can differ in a nonabelian group. To state our
criterion for Problem~\ref{prob:one-sided}, let
\(\Cl_G(g)=\{ugu^{-1}:u\in G\}\) be the conjugacy class of \(g\in G\).
The \emph{FC-centre} of \(G\) is the subgroup
\begin{equation}\label{eq:fc-centre}
 H=\FC(G)=\{g\in G:|\Cl_G(g)|<\infty\}.
\end{equation}

For $L\leq G$, let $[G:L]$ denote the number of left cosets
of $L$ in $G$. We show that Problem~\ref{prob:one-sided}
has an affirmative answer if and only if $[G:H]<\infty$.
However, the infinite dihedral group shows that the stronger
conclusion in Problem~\ref{prob:both} can fail even when
$[G:H]=2$.

\medskip
\noindent\textbf{(1) Product sets in right-thick sets.} A set \(T\subseteq G\) is called \emph{right-thick} if for
every finite set \(F\subseteq G\) there exists \(t\in G\)
such that \(Ft\subseteq T\).
When \(G\) is amenable, a set \(T\subseteq G\) is right-thick
if and only if it has upper density one along some left
F{\o}lner sequence (Lemma~\ref{lem:thick-density}). Our first result characterizes the groups in which every
right-thick set contains an infinite product set.
In fact, we obtain a stronger conclusion involving finite
products of arbitrary length. To state it, we introduce
the following notation. Let \(x=(x_i)_{i\geq1}\) be a sequence in \(G\).
For each nonempty finite set
\(F=\{i_1<\cdots<i_s\}\subseteq\N\), define
\[
 p_x(F)=x_{i_1}\cdots x_{i_s},
\]
and set \(p_x(\varnothing)=\id\).
The \emph{finite products set} generated by \(x\) is
\[
 \FP(x)=\{p_x(F):F\subseteq\N,\ 0<|F|<\infty\}.
\]
We call \(x\) \emph{proper} if the map \(F\mapsto p_x(F)\)
is injective on the family of all finite subsets of \(\N\),
including the empty set. The following theorem holds without assuming amenability.

\begin{theorem}\label{thm:thick}
Let \(G\) be a countably infinite group. The following conditions are
equivalent.
\begin{enumerate}
\item \([G:\FC(G)]<\infty\).
\item Every right-thick subset of \(G\) contains \(\FP(x)\) for a proper
sequence \(x\) of pairwise commuting elements of \(\FC(G)\).
\item Every right-thick subset of \(G\) contains \(BC\) for some infinite
sets \(B,C\subseteq G\).
\end{enumerate}
\end{theorem}

We outline the proof in Section~\ref{sec:thick}.
If \([G:H]<\infty\), the centralizer in \(H\) of any finite
subset of \(H\) has finite index in \(G\) and hence meets
every right-thick set in infinitely many points.
This allows us to construct the desired proper, pairwise
commuting sequence inductively.
Conversely, if \([G:H]=\infty\), we construct a right-thick
set \(T\) that meets each left coset of \(H\) in finitely many
points and in which only elements of \(H\) occur infinitely
often as right differences.
If \(BC\subseteq T\) with \(B\) infinite, then $(bc)^{-1}(bc')=c^{-1}c'$
implies that \(c^{-1}c'\in H\) for all \(c,c'\in C\).
Thus \(C\) lies in a single left coset of \(H\), forcing
\(bC\), and hence \(C\), to be finite.

\medskip
\noindent\textbf{(2) Positive density along a one-sided sequence.}
For an amenable group \(G\), let \(\PL(G)\) denote the
assertion that for every left F{\o}lner sequence \(\Phi\)
in \(G\), every set \(A\subseteq G\) with
\(\dens_\Phi(A)>0\) contains an infinite product set.
Define \(\PR(G)\) analogously using right F{\o}lner
sequences. A sequence \((E_N)_{N\geq1}\) of subsets of \(G\) is called
\emph{increasing} if \(E_N\subseteq E_{N+1}\) for all
\(N\geq1\), and \emph{exhaustive} if
\(\bigcup_{N\geq1}E_N=G\).

The same finite-index condition characterizes both
$\PL(G)$ and $\PR(G)$.
\begin{theorem}\label{thm:density}
Let \(G\) be a countably infinite amenable group. The following conditions
are equivalent.
\begin{enumerate}
\item \([G:\FC(G)]<\infty\).
\item \(\PL(G)\) holds.
\item \(\PR(G)\) holds.
\item For every left F{\o}lner sequence \(\Phi\) and every \(A\subseteq G\)
with \(\dens_\Phi(A)=1\), there is a proper sequence \(x\) of pairwise
commuting elements of \(\FC(G)\) such that \(\FP(x)\subseteq A\).
\end{enumerate}
If \([G:\FC(G)]=\infty\), there are \(U\subseteq G\) and an increasing
exhaustive left F{\o}lner sequence \(E=(E_N)\) such that
\(d_E(U)=1\) and \(U\) contains no infinite product set.
\end{theorem}

A group is \emph{virtually abelian} if it has an abelian subgroup of
finite index. For finitely generated groups the criterion takes a
particularly simple form.

\begin{corollary}\label{cor:fg}
For a finitely generated infinite amenable group \(G\), the property
\(\PL(G)\) holds if and only if \(G\) is virtually abelian.
\end{corollary}

In Section~\ref{sec:density}, we prove the positive direction
of Theorem~\ref{thm:density} by restricting to a coset \(rH\)
on which \(A\) has positive relative upper density.
Passing to a suitable subsequence, we obtain a left
F{\o}lner sequence
\(\Psi_j=r^{-1}(\Phi_{n_j}\cap rH)\) in \(H\).
Since \(H\) is an FC-group, this sequence is two-sided,
and Theorem~\ref{thm:mrr} applies.
For the converse, we adapt the construction in
Section~\ref{sec:thick} to obtain a set containing no
infinite product set, yet having density one along an
increasing exhaustive left F{\o}lner sequence and upper
density zero along every right F{\o}lner sequence.
We also consider products arising from a single sequence.
Fix a left F{\o}lner sequence \(\Phi\) and an abelian
subgroup \(K\leq G\) of finite index.
Corollary~\ref{cor:higher} shows that every set
\(A\subseteq G\) with \(\dens_\Phi(A)>0\) contains $\{ax_i:i\geq1\}\cup\{ax_ix_j:i<j\}$
for some \(a\in G\) and some sequence \((x_i)_{i\geq1}\)
of distinct, pairwise commuting elements of \(G\)
if and only if the subgroup of squares in \(K\) has
finite index in \(K\).
This condition is automatic when \(G\) is finitely
generated (Corollary~\ref{cor:higher-fg}).

\medskip
\noindent\textbf{(3) Counterexamples and the order of the factors.} In Section~\ref{sec:examples}, we construct an explicit
subset of the discrete Heisenberg group that has density
one along a left F{\o}lner sequence but contains no infinite
product set (Proposition~\ref{prop:heisenberg}). We then give a negative answer to Problem~\ref{prob:both}
using the infinite dihedral group
generated by a rotation \(r\) of infinite order and a reflection
\(s\), with \(s^2=\id\) and \(srs=r^{-1}\). Its rotation subgroup
has index two, so Corollary~\ref{cor:fg} applies.
Nevertheless, the set $A=\{r^ns:n\geq1\}$
has density \(1/4\) along every two-sided F{\o}lner sequence
and contains no set of the form \(BC\cup CB\) with both
factors infinite (Proposition~\ref{prop:dihedral}).
Indeed, if \(BC\cup CB\subseteq A\), we may assume by
symmetry that \(B\) consists of rotations and \(C\) of
reflections. For any fixed \(r^ns\in C\), the identities $r^m(r^ns)=r^{n+m}s,$ $(r^ns)r^m=r^{n-m}s$
force \(|m|<n\) for every \(r^m\in B\).
Hence \(B\) is finite.

\medskip
The rest of the paper is organized as follows.
In Section~\ref{sec:thick}, we give a construction used in both
main theorems (Proposition~\ref{prop:blocks}) and establish the
criterion for right-thick sets (Theorem~\ref{thm:thick}).
In Section~\ref{sec:density}, we settle the one-sided density
problem (Theorem~\ref{thm:density}) by reducing the finite-index
case to FC-groups (Lemmas~\ref{lem:cosets} and~\ref{lem:fc-two-sided})
and constructing a density-one counterexample in the infinite-index
case (Proposition~\ref{prop:exhaustive}).
Section~\ref{sec:examples} gives explicit counterexamples
(Propositions~\ref{prop:heisenberg} and~\ref{prop:dihedral})
and shows that the density-one hypothesis is sharp
(Proposition~\ref{prop:straus}).
Finally, Section~\ref{sec:conclusion} discusses products of
$k\geq 3$ infinite sets.

\Needspace{12\baselineskip}
\section{Right-thick sets}\label{sec:thick}

For \(T\subseteq G\), Let $D(T)=\{g\in G:\{u\in T:ug\in T\}\text{ is infinite}\}.$
Thus \(g\in D(T)\) if the right difference \(u^{-1}v=g\) occurs
for infinitely many pairs \(u,v\in T\). If \(BC\subseteq T\) with
\(B\) infinite, then \(C^{-1}C\subseteq D(T)\), where
\(C^{-1}=\{c^{-1}:c\in C\}\). Indeed, for fixed \(c,c'\in C\)
the pairs \(bc,bc'\) are distinct as \(b\) ranges over \(B\).

Every right-thick set \(T\) satisfies \(H\subseteq D(T)\), where
\(H=\FC(G)\). To see this, fix \(h\in H\) and put
\(P=\{\id\}\cup\Cl_G(h)\). For an arbitrarily large finite set
\(F\subseteq G\), choose \(t\) such that \(PFt\subseteq T\).
For each \(u\in Ft\) we have \(u\in T\) and
\(uh=(uhu^{-1})u\in T\). Since \(|Ft|=|F|\), this proves the
inclusion. When \([G:H]=\infty\), we shall attain equality while
keeping all intersections with left \(H\)-cosets finite.

Write \(C_G(g)=\{u\in G:ug=gu\}\) for the centralizer of \(g\)
and \(Z(G)=\bigcap_{g\in G}C_G(g)\) for the centre of \(G\).
The map \(uC_G(g)\mapsto ugu^{-1}\) is a bijection from the left
cosets of \(C_G(g)\) onto \(\Cl_G(g)\), since two conjugates are
equal precisely when the corresponding cosets agree. In particular,
\(g\in H\) if and only if \([G:C_G(g)]<\infty\). A group in which
every conjugacy class is finite is called an \emph{FC-group}.

\begin{lemma}\label{lem:fc}
For every group \(G\), the set \(\FC(G)\) is a characteristic subgroup,
and is an FC-group in its own right.
\end{lemma}

\begin{proof}
Let $H=\mathrm{FC}(G)$. Clearly, $e\in H$. For any $x,y\in H$,
we have $\operatorname{Cl}_G(xy^{-1})
\subseteq
\operatorname{Cl}_G(x)\operatorname{Cl}_G(y)^{-1}.$
Thus $xy^{-1}\in H$, and hence $H$ is a subgroup of $G$.
Moreover, for every $\varphi\in\operatorname{Aut}(G)$ and
$x\in G$, we have  $\operatorname{Cl}_G(\varphi(x))
=\varphi(\operatorname{Cl}_G(x)).$
Consequently, $\varphi(H)=H$, so $H$ is characteristic in $G$.
Finally, for every $x\in H$, $\operatorname{Cl}_H(x)\subseteq\operatorname{Cl}_G(x).$
Since the latter is finite, $H$ is itself an FC-group.
\end{proof}

Since inversion interchanges left and right cosets, the following
lemma is an immediate consequence of a result of
Neumann~\cite{Neumann}. For completeness, we include a direct proof.

\begin{lemma}[{\cite{Neumann}}]\label{lem:neumann}
A group cannot be covered by finitely many left cosets of subgroups
of infinite index.
\end{lemma}

\begin{proof}
Suppose, to the contrary, that the group \(G\) can be covered by finitely
many left cosets of infinite-index subgroups. Among all such
covers, choose one involving the fewest distinct subgroups,
say \(L_1,\ldots,L_r\). Let\[
 G=\bigcup_{i=1}^r\bigcup_{j=1}^{s_i}a_{ij}L_i,
 \qquad [G:L_i]=\infty .
\]

The case \(r=1\) is
impossible by the definition of infinite index. If \(r>1\),  there exists a left coset \(gL_r\) not in $\bigcup_{j=1}^{s_r}a_{rj}L_r$ since \([G:L_r]=\infty\). Hence \[
 gL_r\subseteq\bigcup_{i<r,j}a_{ij}L_i, \qquad a_{r\ell}L_r=a_{r\ell}g^{-1}gL_r\subseteq
 \bigcup_{i=1}^{r-1}\bigcup_j a_{r\ell}g^{-1}a_{ij}L_i.
\]
Thus \(G\) can be covered by finitely many left cosets of
\(L_1,\ldots,L_{r-1}\), contrary to the minimality of \(r\).
\end{proof}

When $[G:\FC(G)]=\infty$, we use Lemma~\ref{lem:neumann}
to choose right translates of prescribed finite sets whose
union contains no infinite product set.
\begin{proposition}\label{prop:blocks}
Let \(G\) be a countably infinite group and let \(H=\FC(G)\).
Suppose that \([G:H]=\infty\). For every sequence
\((K_n)_{n\geq1}\) of nonempty finite subsets of \(G\),
there exist elements \(t_1,t_2,\ldots\in G\) such that,
setting
\[
 V_n=K_nt_n \quad\text{and}\quad U=\bigcup_{n\geq1}V_n,
\]
the following hold.
\begin{enumerate}
\item The sets \(\pi(V_n)\) are pairwise disjoint,
where \(\pi:G\to G/H\) is the quotient map.

\item For every \(g\in G\), \(U\cap gH\) is finite.

\item For every \(g\in G\setminus H\), \(\{u\in U:ug\in U\}\) is finite.

\item \(U\) contains no \(BC\) with \(B,C\) both infinite.

\item For every \(t\in G\) and every sequence
\((b_i)_{i\geq1}\) of distinct elements of \(G\), there exist
indices \(i<j\) such that \(tb_jb_i\notin U\).
\end{enumerate}
\end{proposition}

\begin{proof}
By Lemma~\ref{lem:fc}, \(H\) is normal in \(G\).
Enumerate \(G\setminus H=\{g_1,g_2,\ldots\}\).
We choose \(t_1,t_2,\ldots\) inductively.
Suppose that \(t_1,\ldots,t_{n-1}\) have been chosen, and put
\[
 S_{n-1}=\bigcup_{j<n}V_j,
\]
where \(S_0=\varnothing\). We claim that there exists \(t\in G\)
such that \(V=K_nt\) satisfies
\begin{align}
 \pi(V)\cap\pi(S_{n-1})&=\varnothing,
 \label{eq:quotient-separation}\\
 Vg_i\cap V&=\varnothing &&(1\leq i\leq n),
 \label{eq:internal}\\
 Vg_i\cap S_{n-1}&=\varnothing,\quad
 S_{n-1}g_i\cap V=\varnothing &&(1\leq i\leq n).
 \label{eq:cross}
\end{align}

If \eqref{eq:quotient-separation} fails, then
\(t\in k^{-1}sH\) for some \(k\in K_n\) and \(s\in S_{n-1}\).
If \eqref{eq:internal} fails, then \(ktg_i=k't\) for some
\(k,k'\in K_n\) and \(i\leq n\), whence
\begin{equation}\label{eq:conjugation-equation}
 tg_it^{-1}=k^{-1}k'\in K_n^{-1}K_n.
\end{equation}
Fix \(i,k,k'\) and suppose that \(t_0\) is a solution of
\eqref{eq:conjugation-equation}. Then
\[
 tg_it^{-1}=t_0g_it_0^{-1}
 \quad\Longleftrightarrow\quad
 t_0^{-1}t\in C_G(g_i).
\]
Thus the solution set is the left coset \(t_0C_G(g_i)\).
Since \(g_i\notin H\), we have \([G:C_G(g_i)]=\infty\). Finally, \eqref{eq:cross} fails only if
$ t=k^{-1}sg_i^{-1}$, $t=k^{-1}sg_i$ for some \(k\in K_n\),
\(s\in S_{n-1}\) and \(i\leq n\).

Since each singleton is a coset of the trivial subgroup,
all forbidden values of \(t\) are covered by finitely many
left cosets of infinite-index subgroups.
By Lemma~\ref{lem:neumann}, there exists \(t_n\in G\)
satisfying \eqref{eq:quotient-separation}--\eqref{eq:cross}.
This proves the claim.

Clearly, (i) follows from \eqref{eq:quotient-separation}.  If \(gH\) meets both \(V_n\) and \(V_m\), then
\(gH\in\pi(V_n)\cap\pi(V_m)\), implying \(n=m\) by (i).
Since each \(V_n\) is finite, (ii) follows.

To prove (iii), suppose that \(u\in V_n\) and \(ug_i\in V_m\).
Then \(\max\{m,n\}<i\), since otherwise either
\eqref{eq:internal} or \eqref{eq:cross} is violated at step
\(\max\{m,n\}\). Hence $u\in U:ug_i\in U\}\subseteq\bigcup_{n<i}V_n$,
which is finite.

To prove (iv), suppose to the contrary that \(BC\subseteq U\)
for some infinite sets \(B,C\subseteq G\).
Fix \(b_0\in B\) and \(c_0\in C\). For each \(c\in C\), we have $(Bc_0)(c_0^{-1}c)=Bc\subseteq U.$
Since \(Bc_0\) is an infinite subset of \(U\), it follows
from (iii) that \(c_0^{-1}c\in H\) for every \(c\in C\).
Hence \(C\subseteq c_0H\), and consequently $ b_0C\subseteq U\cap b_0c_0H,$
contradicting (ii).

To prove (v), suppose to the contrary that \(tb_jb_i\in U\)
whenever \(i<j\), where the \(b_i\) are pairwise distinct.
For each fixed \(i\), we have $ (tb_jb_1)(b_1^{-1}b_i)=tb_jb_i\in U$, $j>i$.
Since the elements \(tb_jb_1\) are distinct and belong to \(U\),
(iii) implies that \(b_1^{-1}b_i\in H\).
Thus \(b_i\in b_1H\) for all \(i\). Since \(H\) is normal, \(b_1H b_1H=b_1^2H\). Consequently $\{tb_jb_1:j>1\}\subseteq U\cap tb_1^2H,$ again contradicting (ii).
\end{proof}

We next treat the finite-index case. At each step of the construction
we need an element which commutes with the earlier terms and extends
each of their subset products into the given thick set.

\Needspace{7\baselineskip}
\begin{lemma}\label{lem:thick-reservoir}
Let \(G\) be infinite.
\begin{enumerate}
\item If \(T\) is right-thick and \(P\subseteq G\) is finite, then
\(\bigcap_{p\in P}p^{-1}T\) is right-thick.
\item If \(W\) is right-thick and \(L\leq G\) has finite index, then
\(W\cap L\) is infinite.
\end{enumerate}
\end{lemma}

\begin{proof}
For (i), let \(F\subseteq G\) be finite. Since \(PF\) is finite and \(T\) is right-thick, there exists \(t\in G\) such that \(PFt\subseteq T\). Then \(Ft\subseteq\bigcap_{p\in P}p^{-1}T\). The case \(P=\varnothing\) is immediate, as the empty intersection is \(G\).

For (ii), let \(d=[G:L]\) and choose \(f_1,\ldots,f_d\in G\)
such that $G=\bigcup_{j=1}^{d}f_j^{-1}L.$
Since \(G\) is infinite and \(d<\infty\), \(L\) is infinite.
Let \(M\geq1\) be an integer and choose \(E\subseteq L\)
with \(|E|=M\). Since \(W\) is right-thick, there exists
\(t\in G\) such that $Ef_jt\subseteq W$ for $1\leq j\leq d$. For $t\in G$, there exists some \(j\) such that \(t\in f_j^{-1}L\). Hence \(f_jt\in L\) and \(Ef_jt\subseteq W\cap L\). Thus $|W\cap L|\geq |Ef_jt|=|E|=M.$
As \(M\) was arbitrary, \(W\cap L\) is infinite.
\end{proof}

\begin{proof}[Proof of Theorem~\ref{thm:thick}]
Assume (i) and let \(T\subseteq G\) be right-thick.
We construct a proper sequence \(x=(x_i)_{i\geq1}\) of pairwise
commuting elements of \(H=\FC(G)\) such that \(\FP(x)\subseteq T\).

Suppose that, for some \(n\geq0\), we have chosen pairwise
commuting elements \(x_1,\ldots,x_n\in H\) such that all \(2^n\)
subset products are distinct and all nonempty subset products
belong to \(T\). Set
\[
 P_n=\{p_x(F):F\subseteq\{1,\ldots,n\}\},
 \qquad
 L_n=H\cap\bigcap_{i=1}^{n}C_G(x_i),
 \qquad
 W_n=\bigcap_{p\in P_n}p^{-1}T.
\]
In particular, \(P_0=\{\id\}\), \(L_0=H\) and \(W_0=T\).

By (i) and the definition of \(H=\FC(G)\), the subgroups
\(H,C_G(x_1),\ldots,C_G(x_n)\) all have finite index in \(G\).
Hence
\[
 [G:L_n]\leq [G:H]\prod_{i=1}^{n}[G:C_G(x_i)]<\infty.
\]

By Lemma~\ref{lem:thick-reservoir}, \(W_n\) is right-thick
and \(W_n\cap L_n\) is infinite.
Since \(P_n^{-1}P_n\) is finite, we choose
\begin{equation}\label{eq:proper-choice}
 x_{n+1}\in (W_n\cap L_n)\setminus P_n^{-1}P_n.
\end{equation}

By the definitions of \(L_n\) and \(W_n\), \(x_{n+1}\) belongs
to \(H\), commutes with each \(x_i\) for \(i\leq n\), and
satisfies \(P_nx_{n+1}\subseteq T\).
Moreover, \eqref{eq:proper-choice} implies that
\(P_n\cap P_nx_{n+1}=\varnothing\). Thus
$$P_{n+1}=P_n\sqcup P_nx_{n+1}
 \quad\text{and}\quad
 |P_{n+1}|=2|P_n|=2^{n+1}.$$
Here \(\sqcup\) denotes a disjoint union. This completes the induction.  By construction, \(x\) is proper and \(\FP(x)\subseteq T\),
proving (ii).

For (ii) \(\Rightarrow\) (iii), let \(B=\{x_{2i}:i\geq1\}\) and \(C=\{x_{2i-1}:i\geq1\}\).
Both sets are infinite by properness, and \(BC\subseteq\FP(x)\subseteq T\) by commutativity.

Finally, we prove (iii) \(\Rightarrow\) (i) by contradiction. Suppose that \([G:H]=\infty\) and let \((K_n)_{n\geq1}\) be an increasing finite exhaustion of \(G\). By Proposition~\ref{prop:blocks}(iv), there exist \(t_1,t_2,\ldots\in G\) such that $U=\bigcup_{n\geq1}K_nt_n$
contains no infinite product set. For every finite \(F\subseteq G\), there exists \(n\) such
that \(F\subseteq K_n\), whence \(Ft_n\subseteq U\). Thus \(U\) is right-thick, contradicting (iii).
This completes the proof of Theorem~\ref{thm:thick}.
\end{proof}

\section{Sets of positive density}\label{sec:density}

For $b_n>0$, we write $a_n=o(b_n)$ if $a_n/b_n\to0$,
$a_n\sim b_n$ if $a_n/b_n\to1$, and $a_n=O(b_n)$ if
$|a_n|\leq Cb_n$ for some constant $C>0$ and all sufficiently
large $n$. For positive sequences, we write $a_n\asymp b_n$
if $a_n=O(b_n)$ and $b_n=O(a_n)$. Implicit constants may
depend on fixed group elements.

The following lemma allows us to pass to a finite-index subgroup
without decreasing the upper density. Bergelson et al.~
\cite{BCRZ} proved a related result for normal
subgroups $L$ of $G$ such that $G/L$ is compact. For discrete
groups, this is equivalent to $[G:L]<\infty$. Our argument
does not require $L$ to be normal, a fact we shall use in
Corollary~\ref{cor:higher}.

\begin{lemma}\label{lem:cosets}
Let \(\Phi=(\Phi_n)_{n\geq1}\) be a left F{\o}lner sequence
in an infinite group \(G\), and let \(L\) be a subgroup of
\(G\) of finite index \(d\). Then the following hold.
\begin{enumerate}
\item[(i)] \(|\Phi_n|\to\infty\) as \(n\to\infty\).

\item[(ii)] For every \(r\in G\),
\[
 |\Phi_n\cap rL|=\left(\frac{1}{d}+o(1)\right)|\Phi_n|.
\]

\item[(iii)] For every \(A\subseteq G\) with
\(\dens_\Phi(A)=\delta>0\), there exist \(r\in G\) and a
subsequence \((\Phi_{n_j})_{j\geq1}\) of \(\Phi\) such that
the sequence \(\Psi=(\Psi_j)_{j\geq1}\) defined by $\Psi_j=r^{-1}(\Phi_{n_j}\cap rL)$
is a left F{\o}lner sequence in \(L\) satisfying $ \dens_\Psi(r^{-1}A\cap L)\geq\delta.$
\end{enumerate}
\end{lemma}

\begin{proof}
To prove (i), suppose by contradiction that \(|\Phi_n|\leq M\)
for infinitely many \(n\), where \(M\in\N\).
Let \(F=\{g_1,\ldots,g_{M+1}\}\subseteq G\).
For all sufficiently large such \(n\), \eqref{eq:left-folner} gives,
\[
 |g_i\Phi_n\sd\Phi_n|<|\Phi_n|/(M+1)<1
 \qquad(1\leq i\leq M+1).
\]
Hence \(g_i\Phi_n=\Phi_n=0\) for each \(i\). For \(x\in\Phi_n\), \(Fx\subseteq\Phi_n\). Thus $M+1=|Fx|\leq|\Phi_n|\leq M,$ a contradiction.

For (ii), let \(r_1L,\ldots,r_dL\) be the distinct left cosets
of \(L\) in \(G\), and let \(a_i(n)=|\Phi_n\cap r_iL|\).
Let \(i\in\{1,\ldots,d\}\). For each \(j\), left multiplication
by \(q_j=r_jr_i^{-1}\) maps \(r_iL\) bijectively onto \(r_jL\).
Hence, by \eqref{eq:left-folner}, $|a_i(n)-a_j(n)|
 \leq |q_j\Phi_n\sd\Phi_n|=o(|\Phi_n|).$
Since \(d\) is fixed, summing over all \(j\) yields
\[
 |\Phi_n|=\sum_{j=1}^{d}a_j(n)
 =d\,a_i(n)+o(|\Phi_n|).
\]
Then we have
\[
 |\Phi_n\cap r_iL|=\left(\frac1d+o(1)\right)|\Phi_n|,
\]
as desired.

For (iii), by the definition of the upper density, we have
\[
 \delta=\dens_\Phi(A)
 \leq\sum_{i=1}^{d}\dens_\Phi(A\cap r_iL),
\]
and hence there exists a left coset \(rL\) such that
\(\dens_\Phi(A\cap rL)\geq\delta/d\).
By (ii), \(|\Phi_n\cap rL|\sim|\Phi_n|/d\).
Discarding finitely many initial terms and relabelling,
set \(\Psi_n=r^{-1}(\Phi_n\cap rL)\). Then
$$\dens_\Psi(r^{-1}A\cap L)=\limsup_{n\to\infty}
 \frac{|A\cap\Phi_n\cap rL|}{|\Phi_n\cap rL|}=d\,\dens_\Phi(A\cap rL)\geq\delta.$$
It remains to show that \(\Psi\) is left F{\o}lner in \(L\).
Fix \(h\in L\) and put \(q=rhr^{-1}\). Since \(q(rL)=rL\) and \(\Phi\) is left F{\o}lner,
it follows that
$$|h\Psi_n\sd\Psi_n|=|(q\Phi_n\sd\Phi_n)\cap rL|\leq |q\Phi_n\sd\Phi_n|=o(|\Phi_n|)=o(|\Psi_n|),$$
This proves (iii).
\end{proof}

Paterson~\cite{Paterson} proved that a discrete amenable group is an FC-group if and only if
every left-invariant mean is right-invariant. Note that right-thick sets are called left thick
in~\cite{Paterson}. We shall use the following analogous property of F{\o}lner sequences.

\Needspace{8\baselineskip}
\begin{lemma}\label{lem:fc-two-sided}
Every left F{\o}lner sequence in an FC-group is two-sided.
\end{lemma}

\begin{proof}
Let \(\Phi=(\Phi_n)_{n\geq1}\) be a left F{\o}lner sequence
in the FC-group \(G\). Let \(F\) be a finite set  and \(g\in G\).
Since \(xg=(xgx^{-1})x\) for every \(x\in G\), we have
\[
 Fg\setminus F\subseteq
 \bigcup_{h\in\Cl_G(g)}(hF\setminus F)
\]
As translations preserve cardinality, it follows that
\begin{equation}\label{eq:fc-difference}
|Fg\sd F|=2|Fg\setminus F|\leq 2\sum_{h\in\Cl_G(g)}|hF\setminus F|=\sum_{h\in\Cl_G(g)}|hF\sd F|.
\end{equation}
Since \(\Cl_G(g)\) is finite, taking \(F=\Phi_n\) in
\eqref{eq:fc-difference} and applying \eqref{eq:left-folner}
yields
\[
 |\Phi_ng\sd\Phi_n|=o(|\Phi_n|).
\]
As \(g\) was arbitrary, \(\Phi\) is two-sided.
\end{proof}

The next lemma allows us to apply Theorem~\ref{thm:thick}
in the density-one case.
\begin{lemma}\label{lem:thick-density}
In a countably infinite amenable group, a set is right-thick if and
only if it has upper density one along some left F{\o}lner sequence.
\end{lemma}

\begin{proof}
Suppose first that \(T\) is right-thick. By amenability, there exists a left F{\o}lner sequence
\((F_n)\) in \(G\). For each \(n\), choose \(t_n\in G\) such that
\(\Phi_n=F_nt_n\subseteq T\). Since $|g\Phi_n\sd\Phi_n|=|gF_n\sd F_n|=o(|F_n|)$
for every \(g\in G\), \(\Phi\) is left F{\o}lner. Clearly, \(d_\Phi(T)=1\).

Conversely, suppose that \(\dens_\Phi(T)=1\) for some left
F{\o}lner sequence \(\Phi\). Choose a subsequence \((\Phi_{n_j})\)
of \(\Phi\) such that \(|\Phi_{n_j}\setminus T|=o(|\Phi_{n_j}|)\).
Let \(F\subseteq G\) be finite. Then
$$|\{t\in \Phi_{n_j}:Ft\nsubseteq T\}|\leq\sum_{f\in F}|f\Phi_{n_j}\setminus T|\leq |F|\,|\Phi_{n_j}\setminus T|
   +\sum_{f\in F}|f\Phi_{n_j}\sd \Phi_{n_j}|=o(|\Phi_{n_j}|).$$
For sufficiently large $j$, there exists $t\in\Phi_{n_j}$
such that $Ft\subseteq T$. Hence $T$ is right-thick.
\end{proof}

We next construct the counterexample required for the proof
of Theorem~\ref{thm:density}.

\begin{proposition}\label{prop:exhaustive}
Let \(G\) be a countably infinite amenable group with
\([G:\FC(G)]=\infty\). Then there exist a set \(U\subseteq G\)
and an increasing exhaustive left F{\o}lner sequence \(E=(E_N)\)
such that \(U\) contains no infinite product set and $ d_E(U)=1,$ $d^*_{\mathrm R,G}(U)=0.$
\end{proposition}

\begin{proof}
Let \(H=\FC(G)\),  \((K_n)_{n\geq 1}\) be a left F{\o}lner sequence  of $G$, \(V_n=K_nt_n\) and \(U=\bigcup_{n\geq1}V_n\). By Proposition~\ref{prop:blocks}, the sets \(V_n\)
are pairwise disjoint and \(U\) contains no infinite product set.
Enumerate \(G=\{z_1,z_2,\ldots\}\) and set
\[
 Q_N=\{z_1,\ldots,z_N\},\qquad
 E_N=\left(\bigcup_{n=1}^{N}V_n\right)\cup Q_N,\qquad
 T_N=\sum_{n=1}^{N}|K_n|.
\]
Clearly, the sets \(E_N\) increase and exhaust \(G\), and $ T_N\leq |E_N|\leq T_N+N.$
Since \(|K_n|\to\infty\) by Lemma~\ref{lem:cosets}(i),
we have \(N=o(T_N)\).
For each \(g\in G\), we have \(|gV_n\sd V_n|=|gK_n\sd K_n|\) and
\(|gQ_N\sd Q_N|\leq2N\). Hence
\begin{equation}\label{eq:weighted-boundary}
\frac{|gE_N\sd E_N|}{|E_N|}\leq\frac{\sum_{n=1}^{N}|gV_n\sd V_n|+|gQ_N\sd Q_N|}{T_N}\leq\frac{\sum_{n=1}^{N}|gK_n\sd K_n|+2N}{T_N}
 \longrightarrow0.
\end{equation}
Thus \(E=(E_N)\) is left F{\o}lner.
Moreover, since \(E_N\setminus U\subseteq Q_N\), it follows that
\[
 0\leq 1-\frac{|U\cap E_N|}{|E_N|}
 \leq\frac{N}{T_N}=o(1),
\]
yielding \(d_E(U)=1\).

Finally, let \(\Psi=(\Psi_n)\) be an arbitrary right
F{\o}lner sequence in \(G\) and \(m\in\N\).
Since \([G:H]=\infty\), choose \(r_1,\ldots,r_m\)
in distinct left \(H\)-cosets.
Let \(U_i=Ur_i^{-1}\) for \(1\leq i\leq m\).
For \(i\ne j\), each
\(v\in Ur_i^{-1}\cap Ur_j^{-1}\) gives \(vr_i,(vr_i)(r_i^{-1}r_j)\in U\). Since \(r_i^{-1}r_j\notin H\), by Proposition~\ref{prop:blocks}(iii), we have $|U_i\cap U_j|
 =|\{u\in U:ur_i^{-1}r_j\in U\}|<\infty$.
By the right F{\o}lner property, $ |U_i\cap\Psi_n|
 =|U\cap\Psi_nr_i|
 =|U\cap\Psi_n|+o(|\Psi_n|).$
It follows that
$$m|U\cap\Psi_n|=\sum_{i=1}^{m}|U_i\cap\Psi_n|+o(|\Psi_n|)\leq|\Psi_n|+\sum_{1\leq i<j\leq m}|U_i\cap U_j|
       +o(|\Psi_n|)=(1+o(1))|\Psi_n|,$$
where the last equality follows from Lemma~\ref{lem:cosets}(i)
applied to \((\Psi_n^{-1})\).
Thus \(\dens_\Psi(U)\leq 1/m\).
Since \(m\) and \(\Psi\) were arbitrary,
\(d^*_{\mathrm R,G}(U)=0\).
\end{proof}

\Needspace{8\baselineskip}
\begin{proof}[Proof of Theorem~\ref{thm:density}] Let \(H=\FC(G)\). We first show that (i) implies (ii). Suppose that \([G:H]<\infty\) and let \(\Phi\) be a left F{\o}lner sequence in \(G\) with \(\dens_\Phi(A)>0\). By Lemma~\ref{lem:cosets}(iii), there exist \(r\in G\) and
a left F{\o}lner sequence \(\Psi\) in \(H\) such that $\dens_\Psi(r^{-1}A\cap H)\geq\dens_\Phi(A)>0.$
Since \(G\) is infinite and \(H\) has finite
index, \(H\) is countably infinite. Moreover, \(H\) is an FC-group by Lemma~\ref{lem:fc}. It follows from Lemma~\ref{lem:fc-two-sided} that \(\Psi\) is two-sided. Hence, by Theorem~\ref{thm:mrr}, there exist
infinite sets \(B_0,C_0\subseteq H\) such that $ B_0C_0\subseteq r^{-1}A\cap H.$
Taking \(B=rB_0\) and \(C=C_0\), we obtain \(BC\subseteq A\), proving (ii).

Conversely, suppose that \([G:H]=\infty\). By Proposition~\ref{prop:exhaustive}, there exist a set
\(U\subseteq G\) and an increasing exhaustive left F{\o}lner sequence \(E=(E_N)\) such that $d_E(U)=1,$ $d^*_{\mathrm R,G}(U)=0,$
yet \(U\) contains no infinite product set. Thus (ii) fails.

By Lemma~\ref{lem:thick-density}, the right-thick sets are precisely those of upper density one along some left F{\o}lner sequence. The equivalence of (i) and (iv) now follows from
Theorem~\ref{thm:thick}.

It remains to show that (ii) and (iii) are equivalent. Let \(\Phi=(\Phi_n)_{n\geq1}\) be a left F{\o}lner sequence
in  \(G\), \(\Psi_n=\Phi_n^{-1}\). For every \(g\in G\), we have
\[
 \frac{|g\Psi_n\sd\Psi_n|}{|\Psi_n|}
 =\frac{|\Phi_ng^{-1}\sd\Phi_n|}{|\Phi_n|}
 \quad\text{and}\quad
 \frac{|A^{-1}\cap\Psi_n|}{|\Psi_n|}
 =\frac{|A\cap\Phi_n|}{|\Phi_n|}.
\]
Thus \(\Phi\) is right F{\o}lner if and only if \(\Psi\) is left F{\o}lner, and $\dens_\Psi(A^{-1})=\dens_\Phi(A).$ Since
\[
 BC\subseteq A
 \quad\Longleftrightarrow\quad
 C^{-1}B^{-1}\subseteq A^{-1},
\]
it follows that \(\PL(G)\) and \(\PR(G)\) are equivalent. This completes the proof of Theorem~\ref{thm:density}.
\end{proof}

To prove Corollary~\ref{cor:fg}, we use Schreier's lemma.
\begin{lemma}[{\cite{HRR}}]
\label{lem:schreier}
Every finite-index subgroup of a finitely generated group
is finitely generated.
\end{lemma}

\Needspace{8\baselineskip}
\begin{proof}[Proof of Corollary~\ref{cor:fg}]

Let \(H=\FC(G)\). By Theorem~\ref{thm:density}, it suffices
to show that \([G:H]<\infty\) if and only if \(G\) is
virtually abelian. Suppose first that \([G:H]<\infty\).
Since \(G\) is finitely generated, so is \(H\) by Lemma \ref{lem:schreier}. Let \(h_1,\ldots,h_s\) be generators of \(H\).
Since \(h_i\in H\) for each \(i\), we have $[H:C_H(h_i)]\leq [G:C_G(h_i)]<\infty.$
Since \(Z(H)=\bigcap_{i=1}^{s}C_H(h_i)\), it follows that $[G:Z(H)]=[G:H][H:Z(H)]<\infty.$
Thus \(Z(H)\) is an abelian subgroup of finite index in \(G\), which implies \(G\) is
virtually abelian.

Conversely, suppose that \(G\) has an abelian subgroup \(K\)
of finite index. For each \(k\in K\), we have
\(K\leq C_G(k)\), and hence $[G:C_G(k)]\leq [G:K]<\infty.$
Consequently, \(K\leq H\), and \([G:H]\leq [G:K]<\infty\). This completes the proof of Corollary~\ref{cor:fg}.
\end{proof}

We next consider products of distinct terms of a single sequence.
By the density finite sums theorem of Kra et al.~
\cite{KMRRfinite}, if $A\subseteq\N$ has positive
upper Banach density, then for every $k\geq1$ there exist an
infinite set $B\subseteq\N$ and an integer $t\geq0$ such that
\[
 t+\sum_{b\in F}b\in A
 \qquad (F\subseteq B,\ 1\leq |F|\leq k).
\]
Kra et al.~\cite{KMRRpair} previously proved
the case $k=2$ with $t\in\N$. The bound on the number of
summands is essential (Proposition~\ref{prop:straus}).

We consider the case $k=2$ for pairwise commuting elements in
virtually abelian groups. For an abelian group $K$, write
$K^{(2)}=\{u^2:u\in K\}$ for its subgroup of squares, denoted
by $2K$ in additive notation. We state the following result in multiplicative notation.

\begin{knownresult}[Charamaras and Mountakis {\cite{CM}}]\label{thm:cm}
Let \(K\) be a countably infinite abelian group with
\([K:K^{(2)}]<\infty\), and let \(E\subseteq K\) have positive upper
Banach density. There are an infinite set \(B\subseteq E\) and an
element \(u\in K\) such that $ubc\in E$, $(b,c\in B,\ b\ne c)$.
\end{knownresult}

The finite-index hypothesis is sharp.
Ackelsberg~\cite{Ack} showed that if
$[K:K^{(2)}]=\infty$, then there are sets $E\subseteq K$
of upper Banach density arbitrarily close to one such that $\{ubc:b,c\in B,\ b\neq c\}\not\subseteq E$ for every $u\in K$ and every infinite $B\subseteq K$. The following corollary extends both results to virtually abelian groups.

\begin{corollary}\label{cor:higher}
Let $G$ be a countably infinite group, $K$ an abelian subgroup
of finite index in $G$, and $\Phi$ a left F{\o}lner sequence in $G$.
Then the following hold.
\begin{enumerate}
\item If $[K:K^{(2)}]<\infty$, then every $A\subseteq G$ with
$\dens_\Phi(A)>0$ contains $\{a\,p_x(F):F\subseteq\N,\ 1\leq |F|\leq 2\}$ for some $a\in G$ and some proper sequence $x$ in $K$.

\item If \([K:K^{(2)}]=\infty\), then for every \(\varepsilon>0\)
there is \(A\subseteq G\) with \(d_\Phi(A)>1-\varepsilon\)
such that for every \(a\in G\) and every injective sequence
\((x_i)\) of pairwise commuting elements of \(G\), there are
\(i<j\) with \(ax_ix_j\notin A\).
\end{enumerate}
\end{corollary}

\begin{proof}
For (i), suppose that $[K:K^{(2)}]<\infty$.
By Lemma~\ref{lem:cosets}(iii), there exist $r\in G$ and
a F{\o}lner sequence $\Psi$ in $K$ such that $d_K^*(A_r)\geq\dens_\Psi(A_r)>0,$ $A_r=r^{-1}A\cap K.$ By Theorem \ref{thm:cm}, there exist an infinite set $B\subseteq A_r$ and an element
$t\in K$ such that $tbc\in A_r$ for all distinct $b,c\in B$.

Let $a=rt^{-1}$. We inductively choose a proper sequence
$x=(x_i)_{i\geq1}$ in $tB$. Having chosen $x_1,\ldots,x_n$,
put
\[
 P_n=\{p_x(F):F\subseteq\{1,\ldots,n\}\},
 \qquad P_0=\{\id\}.
\]
Since $tB$ is infinite, we may choose
$x_{n+1}\in tB\setminus P_n^{-1}P_n$.
Then $P_{n+1}=P_n\sqcup P_nx_{n+1}$, ensuring properness.
Writing $x_i=tb_i$ with $b_i\in B$, we obtain
\[
 ax_i=rb_i\in A,\qquad
 ax_ix_j=rtb_ib_j\in A\quad(i<j),
\]
as required.

For (ii), suppose that $[K:K^{(2)}]=\infty$.
We adapt the construction of Ackelsberg~\cite{Ack}.
Fix $\varepsilon>0$ and enumerate $G=\{g_1,g_2,\ldots\}$.
Since $K/K^{(2)}$ is an infinite-dimensional vector space
over $\mathbb F_2$, for each $j\geq1$ there exists a subgroup
$L_j$ of $K$ such that
\[
 K^{(2)}\leq L_j\leq K,\qquad
 \frac{2^{j+1}}{\varepsilon}<[G:L_j]<\infty.
\]
By Lemma~\ref{lem:cosets}(ii), there exists $N_j$ such that
\[
 \frac{|g_jL_j\cap\Phi_n|}{|\Phi_n|}
 <\frac{\varepsilon}{2^{j+1}}
 \qquad(n\geq N_j).
\]
Set
\[
 D_j=g_jL_j\setminus\bigcup_{n<N_j}\Phi_n,\qquad
 A=G\setminus\bigcup_{j\geq1}D_j,
\]
and let $A_J=G\setminus\bigcup_{j=1}^{J}D_j$ for $J\geq0$.
By construction, for every $n\geq1$,
\[
 0\leq\frac{|A_J\cap\Phi_n|-|A\cap\Phi_n|}{|\Phi_n|}
 \leq\sum_{j>J}\frac{\varepsilon}{2^{j+1}}
 =\frac{\varepsilon}{2^{J+1}}.
\]

For $J\geq1$, let
\[
 L=\bigcap_{j=1}^{J}L_j,\qquad
 A'_J=G\setminus\bigcup_{j=1}^{J}g_jL_j.
\]
Since $[G:L]\leq\prod_{j=1}^{J}[G:L_j]<\infty$,
$A'_J$ is a finite union of left cosets of $L$.
Moreover,
\[
 A'_J\subseteq A_J,\qquad
 A_J\setminus A'_J
 \subseteq\bigcup_{j=1}^{J}\bigcup_{n<N_j}\Phi_n,
\]
so $A_J\setminus A'_J$ is finite.
By Lemma~\ref{lem:cosets}(i) and (ii),
$d_\Phi(A_J)=d_\Phi(A'_J)$ exists.
Taking lower and upper limits in the preceding estimate gives
\[
 d_\Phi(A_J)-\frac{\varepsilon}{2^{J+1}}
 \leq\underline d_\Phi(A)
 \leq\dens_\Phi(A)\leq d_\Phi(A_J).
\]
Letting $J\to\infty$ shows that $d_\Phi(A)$ exists.
Taking $J=0$ yields
$d_\Phi(A)\geq1-\varepsilon/2>1-\varepsilon$.

Suppose, to the contrary, that $ax_ix_j\in A$ for all $i<j$,
where $a\in G$ and $(x_i)_{i\geq1}$ is an injective sequence
of pairwise commuting elements of $G$.
Since $[G:K]<\infty$, by the pigeonhole principle, we may
pass to a subsequence and relabel so that $x_i\in x_1K$
for all $i\geq1$.
Let $y_i=x_1^{-1}x_i\in K$ and choose $m\in\N$ such that
$g_m=ax_1^2$. Since $y_ix_1=x_1y_i$, we have
\[
 ax_ix_j=ax_1y_ix_1y_j=ax_1^2y_iy_j
 =g_my_iy_j\in A\qquad(i<j).
\]

Since $[K:L_m]<\infty$, by the pigeonhole principle, there
exist $y\in K$ and an infinite set $I\subseteq\N$ such that
$y_i\in yL_m$ for all $i\in I$.
As $K$ is abelian and $y^2\in K^{(2)}\leq L_m$, we have
\[
 y_iy_j\in y^2L_m=L_m\qquad(i,j\in I).
\]
Fix $i=\min I$. Since $A\cap D_m=\varnothing$, it follows that
\[
 \{ax_ix_j:j\in I,\ j>i\}
 \subseteq A\cap g_mL_m
 \subseteq\bigcup_{n<N_m}\Phi_n.
\]
The left-hand side is infinite by injectivity and left
cancellation, whereas the right-hand side is finite,
a contradiction.
\end{proof}

If $G$ is finitely generated, the condition $[K:K^{(2)}]<\infty$
in Corollary~\ref{cor:higher}(i) is automatic.
\begin{corollary}\label{cor:higher-fg}
Let $G$ be an infinite finitely generated amenable group.
The following are equivalent.
\begin{enumerate}
\item $G$ is virtually abelian.
\item $\PL(G)$ holds.
\item For every left F{\o}lner sequence $\Phi$ in $G$, every
$A\subseteq G$ with $\dens_\Phi(A)>0$ contains $\{a\,p_x(F):F\subseteq\N,\ 1\leq |F|\leq 2\}$ for some $a\in G$ and some proper sequence $x$ of pairwise
commuting elements of $G$.
\end{enumerate}
\end{corollary}

\begin{proof}
By Corollary~\ref{cor:fg}, (i) and (ii) are equivalent.

For (i)$\Rightarrow$(iii), let $K$ be an abelian subgroup of
finite index in $G$. By Lemma~\ref{lem:schreier},
$K=\langle u_1,\ldots,u_s\rangle$ for some $s\in\N$.
Since $K/K^{(2)}$ is abelian and generated by $s$ elements
of order at most two, we have $[K:K^{(2)}]\leq 2^s$.
Thus (iii) follows from Corollary~\ref{cor:higher}(i).

For (iii)$\Rightarrow$(ii), let $\Phi$ and $A$ be as in (iii),
and choose $a$ and $x$ accordingly. Let
\[
 B=\{ax_{2i}:i\geq1\},\qquad C=\{x_{2j-1}:j\geq1\}.
\]
By properness, both $B$ and $C$ are infinite. By commutativity, $BC=\{a\,p_x(\{2i,2j-1\}):i,j\geq1\}\subseteq A.$ Hence $\PL(G)$ holds.
\end{proof}

%\Needspace{23\baselineskip}
\section{Examples and limitations}\label{sec:examples}
We begin with two counterexamples to
Problem~\ref{prob:one-sided}. In both cases, a set of density
one along a left F{\o}lner sequence contains no infinite
product set.

\begin{remark}
Bergelson et al.~\cite[Example~4.12]{BCRZ} constructed a set $T$
containing no decreasing finite products set. We show that $T$
also contains no infinite product set.

Let $G$ be the group of even permutations of $\N$ with finite
support. For $n\geq1$, let
\[
 G_n=\{\sigma\in G:\sigma(i)=i\text{ for all }i>n\}
\]
be the alternating group on $[n]=\{1,\ldots,n\}$.
Composing permutations from right to left, let
\[
 h_n=(1\,n)(2\,3),\qquad V_n=G_{n-1}h_n
 \quad(n\geq5),\qquad T=\bigcup_{n\geq5}V_n.
\]
Since $G_{n-1}=\{\sigma\in G_n:\sigma(n)=n\}$ and
$h_n^{-1}(n)=1$, for every $\sigma\in G_n$ we have
\[
 \sigma\in V_n
 \iff \sigma h_n^{-1}\in G_{n-1}
 \iff (\sigma h_n^{-1})(n)=n
 \iff \sigma(1)=n.
\]
Hence $V_n=\{\sigma\in G_n:\sigma(1)=n\}$.

Since $G=\bigcup_{n\geq1}G_n$ and $G_n\leq G_{n+1}$,
each $g\in G$ belongs to $G_{n-1}$ for all sufficiently
large $n$. Thus $gV_n=gG_{n-1}h_n=G_{n-1}h_n=V_n.$
It follows that $\Phi=(V_n)_{n\geq5}$ is left F{\o}lner.
Moreover, $d_\Phi(T)=1$ since $V_n\subseteq T$ for every
$n\geq5$.

Let $L=\{\sigma\in G:\sigma(1)=1\}$. Since
$gL=\{\sigma\in G:\sigma(1)=g(1)\}$, each left coset of $L$
meets at most one $V_n$ and hence meets $T$ in a finite set.
Fix $g\notin L$ and choose $m\geq5$ with $g\in G_m$.
For $n>m$ and $\sigma\in V_n$, $(\sigma g)(n)=\sigma(n)\ne n,$ $(\sigma g)(1)=\sigma(g(1))\ne n.$
Thus $n$ is the largest point moved by $\sigma g$, yet
$\sigma g\notin V_n$. In particular, $V_ng\cap T=\varnothing$
for $n>m$, so $\Phi$ is not right F{\o}lner and
\[
 \{\sigma\in T:\sigma g\in T\}\subseteq\bigcup_{n=5}^{m}V_n.
\]
Thus $T$ satisfies (ii) and (iii) of Proposition~\ref{prop:blocks}
with $L$ in place of $H$. The proof of (iv) now shows that $T$
contains no infinite product set. Since $T\cap L=\varnothing$,
for each $x_1\in T$ only finitely many $x\in T$ satisfy $xx_1\in T$,
which also rules out decreasing finite products sets.
\end{remark}

The preceding group is locally finite. Our next example lies in
the discrete Heisenberg group, a finitely generated torsion-free
nilpotent group of class two.

\begin{proposition}\label{prop:heisenberg}
Let $G=\Z^3$ be the discrete Heisenberg group with multiplication
\[
 (x,y,z)(x',y',z')=(x+x',y+y',z+z'+xy').
\]
For each $n\geq1$, let
\[
 K_n=\{(u,v,w)\in G:|u|,|v|\leq n,\ |w|\leq n^3\},
 \qquad s_n=(n^5,n^6,0).
\]
Set $V_n=K_ns_n$, $U=\bigcup_{n\geq1}V_n$ and
\[
 E_N=\left(\bigcup_{n=1}^{N}V_n\right)
 \cup\{-N,\ldots,N\}^3.
\]
Then $U$ contains no infinite product set. Moreover,
$E=(E_N)_{N\geq1}$ is an increasing exhaustive left
F{\o}lner sequence with $d_E(U)=1$.
\end{proposition}

\begin{proof}
For $g=(p,q,r)\in G$, we have $g^{-1}=(-p,-q,pq-r)$ and $g(x,y,z)g^{-1}=(x,y,z+py-qx).$
Thus the conjugacy class of $(x,y,z)$ is infinite whenever
$(x,y)\neq(0,0)$ and is a singleton otherwise. Hence $\FC(G)=Z(G)=\{(0,0,z):z\in\Z\},$ $[G:Z(G)]=\infty.$

Let $a=(1,0,0)$ and $b=(0,1,0)$. Since
$c=aba^{-1}b^{-1}=(0,0,1)$ and
$(x,y,z)=a^xb^yc^{z-xy}$, we have $G=\langle a,b\rangle$.
For each $(u,v,w)\in K_n$, we have
\[
 a(u,v,w)=(u+1,v,w+v),\qquad
 b(u,v,w)=(u,v+1,w).
\]
A point of \(K_n\) leaves \(K_n\) under left multiplication
by \(a\) only if \(u=n\) or \(|w+v|>n^3\). There are precisely \((2n+1)(2n^3+1)\) elements of \(K_n\)
with \(u=n\). For each fixed pair \((u,v)\), the condition
\(|w+v|>n^3\) holds for exactly \(|v|\leq n\) choices of \(w\).
Since there are \((2n+1)^2\) choices for \((u,v)\), it follows
that
$$|aK_n\setminus K_n|\leq (2n+1)(2n^3+1)+n(2n+1)^2=\left(\frac{1}{2n+1}+\frac{n}{2n^3+1}\right)|K_n|.$$
Similarly, \(b(u,v,w)\notin K_n\) if and only if \(v=n\).
Hence
\[|bK_n\setminus K_n|
 =(2n+1)(2n^3+1)
 =\frac{|K_n|}{2n+1}.\]
Since left multiplication preserves cardinality, we obtain
\[
 \frac{|aK_n\sd K_n|}{|K_n|}
 \leq\frac{2}{2n+1}+\frac{2n}{2n^3+1},
 \qquad
 \frac{|bK_n\sd K_n|}{|K_n|}
 =\frac{2}{2n+1}.
\]

For $d\in\{a,b\}$, we have $|d^{-1}K_n\sd K_n|=|dK_n\sd K_n|$. Let \(g\in G\) and write \(g=d_1\cdots d_\ell\), where
\(d_i\in\{a^{\pm1},b^{\pm1}\}\). By repeated application of the triangle inequality and
the above estimates,
\[
 \frac{|gK_n\sd K_n|}{|K_n|}
 \leq\sum_{i=1}^{\ell}
 \frac{|d_iK_n\sd K_n|}{|K_n|}
 \leq\frac{2\ell}{n}\longrightarrow0.
\]
Thus \((K_n)\) is a left F{\o}lner sequence in \(G\). Right translation preserves these
boundary ratios, so \((V_n)\) is left F{\o}lner as well, where
\[
 V_n=K_ns_n=\{(n^5+u,n^6+v,w+un^6):
                   |u|,|v|\leq n,\ |w|\leq n^3\}.
\]
Let \(g=(p,q,r)\notin Z(G)\), Then \((p,q)\neq(0,0)\).
Suppose that \(x\in V_n\) and \(xg\in V_j\). If \(n\neq j\), put \(M=\max\{n,j\}\).
Comparing the first coordinates gives
\begin{equation}\label{eq:heis-cross}
 M^4\leq |n^5-j^5|\leq n+j+|p|\leq 2M+|p|,
\end{equation}
so \(M\) is bounded in terms of \(g\).

If \(n=j\), write $x=(n^5+u,n^6+v,w+un^6),$ $xg=(n^5+u',n^6+v',w'+u'n^6).$
Comparing the first and third coordinates yields
\(u'=u+p\) and
\begin{equation}\label{eq:heis-internal}
 w'-w=r+n^5q+uq-pn^6.
\end{equation}
Since \(|u|\leq n\) and \(|w|,|w'|\leq n^3\), we have $n^5|pn-q|\leq 2n^3+n|q|+|r|.$
As \((p,q)\neq(0,0)\), the integer \(pn-q\) is nonzero
for all sufficiently large \(n\). Thus the above inequality
cannot hold for arbitrarily large \(n\). In either case, \(n\) is bounded in terms of \(g\).
Since each \(V_n\) is finite, it follows that $|\{x\in U:xg\in U\}|<\infty.$

For each $n\geq1$, the first coordinate of every element of
$U_n$ lies in $I_n=[n^5-n,n^5+n]$. Since $n^5+n<(n+1)^5-(n+1),$
the intervals $I_n$ are pairwise disjoint, which implies $V_n$ are pairwise disjoint. For any
$g=(p,q,r)\in G$, we have $gZ(G)=\{(p,q,z):z\in\Z\}.$
Thus $gZ(G)\cap V_n\neq\varnothing$ implies $p\in I_n$.
It follows that each coset of $Z(G)$ meets at most one $V_n$
and hence meets $U$ in only finitely many elements. Thus \(U\) satisfies (ii) and (iii) of Proposition~\ref{prop:blocks}
with \(H=Z(G)\). Hence $U$ contains no infinite product set.

It remains to show that $E=(E_N)_{N\geq1}$ is an increasing exhaustive left F{\o}lner sequence with $d_E(U)=1$. Let $Q_N=\{-N,\ldots,N\}^3$, and  $T_N=\sum_{n=1}^{N}|K_n|.$ Since $|K_n|=(2n+1)^2(2n^3+1)=\Theta(n^5)$ and the sets
$V_n$ are pairwise disjoint, we have
\[
 |E_N|\geq\sum_{n=1}^{N}|V_n|
 =\sum_{n=1}^{N}|K_n|=T_N=\Theta(N^6).
\]

Fix $g\in G$ of word length $\ell$. By the preceding estimates,
\[
 |gV_n\sd V_n|=|gK_n\sd K_n|
 \leq\frac{2\ell}{n}|K_n|=O_g(n^4).
\]
By the same argument as in \eqref{eq:weighted-boundary}, we obtain
\[
 \frac{|gE_N\sd E_N|}{|E_N|}
 \leq
 \frac{\sum_{n=1}^{N}|gV_n\sd V_n|+2|Q_N|}{T_N}
 \longrightarrow0.
\]
Thus $E$ is left F{\o}lner. Moreover, since
$E_N\setminus U\subseteq Q_N$, we have
\[
 0\leq 1-\frac{|U\cap E_N|}{|E_N|}
 \leq\frac{|Q_N|}{T_N}
 =O(N^{-3})\longrightarrow0.
\]
Hence $d_E(U)=1$. Finally, by construction, \(Q_N\) increase and exhaust \(G\), as do the sets \(E_N\). This completes the proof.
\end{proof}

\begin{remark}
It is worth comparing Proposition~\ref{prop:heisenberg} with
Example~6.2 of Charamaras and Mountakis~\cite{CM}. In Section~6
of~\cite{CM}, the authors consider sequences with infinite range
in each coordinate. This restriction is essential for their example.
Indeed, let
\[
 A_0=\bigcup_{m\geq1}
 \bigl((2^m+[m])\times[m]\times[m^2]\bigr),
 \qquad [m]=\{1,\ldots,m\}.
\]
constructed in~\cite[Example~6.2]{CM}.  Choose positive integers $m_1<m_2<\cdots$ such that
$m_{j+1}>2^{m_j}$, and set $u_j=(2^{m_j},0,0)$ and $t=(0,1,1)$.
For any $i<j$, we have $2^{m_i}\leq m_j$ and hence
\[
 tu_ju_i=tu_iu_j=(2^{m_j}+2^{m_i},1,1)\in A_0.
\]
In particular, $A_0$ contains the infinite product set $\{tu_{2i}:i\geq1\}\{u_{2j-1}:j\geq1\}.$

For the set $U$ in Proposition~\ref{prop:heisenberg},
the argument in the proof of Proposition~\ref{prop:blocks}(v)
shows that, for every $t\in G$ and every injective sequence
$(b_i)$ in $G$, there exist $i<j$ such that $tb_jb_i\notin U$.
Moreover, $U$ contains no infinite product set.
\end{remark}

Let $G=\Z\rtimes(\Z/2\Z)$ be the infinite dihedral group
with multiplication
\[
 (x,\varepsilon)(y,\eta)
 =(x+(-1)^\varepsilon y,\varepsilon+\eta),
\]
where the second coordinate is taken modulo $2$.
Let $r=(1,0)$ and $s=(0,1)$. We refer to the elements $r^x$ and $r^xs$ as rotations
and reflections, respectively. Then $G$ is generated by
$r$ and $s$, where $r$ has infinite order, $s^2=\id$ and
$srs=r^{-1}$. For every $(x,\varepsilon)\in G$, $(x,\varepsilon)=r^xs^{\varepsilon}$. The rotation subgroup $\langle r\rangle$ is infinite cyclic of index two in $G$. In particular, $G$ is virtually abelian.

We now turn to Problem~\ref{prob:both}. The following
proposition gives a negative answer even for a group
with a cyclic subgroup of index two.

\begin{proposition}\label{prop:dihedral}
The infinite dihedral group $G$ contains a set $A$ of density
$1/4$ along every two-sided F{\o}lner sequence such that
$BC\cup CB\not\subseteq A$ for all infinite sets $B,C\subseteq G$.
\end{proposition}

\begin{proof}

Let $r=(1,0)$ and $s=(0,1)$. Since $sr^n=r^{-n}s$ for
every $n\in\Z$, the set of reflections is $R=\langle r\rangle s=s\langle r\rangle.$ Let $A=\{r^ns:n\geq1\}$ and $\Phi=(\Phi_N)$ be an arbitrary two-sided F{\o}lner sequence in $G$. Since $[G:\langle r\rangle]=2$, we obtain that by Lemma~\ref{lem:cosets}(ii)
\[
 |\Phi_N\cap R|=\frac12|\Phi_N|+o(|\Phi_N|).
\]
Since $s(r^ns)s=r^{-n}s$, we have $ R=A\sqcup sAs\sqcup\{s\}.$ By the property of the two-sided F{\o}lner, we get
\begin{align*}
 \bigl||\Phi_N\cap A|-|\Phi_N\cap sAs|\bigr|
 &=\bigl||\Phi_N\cap A|-|s\Phi_Ns\cap A|\bigr|\\
 &\leq |(\Phi_N\cap A)\sd (|s\Phi_Ns\cap A)|=|(\Phi_N\sd s\Phi_Ns)\cap A|\\
 &\leq |s\Phi_Ns\sd\Phi_N|\\
 &\leq |s\Phi_N\sd\Phi_N|+|\Phi_Ns\sd\Phi_N|=o(|\Phi_N|).
\end{align*}
Since $|\Phi_N|\to\infty$ by Lemma~\ref{lem:cosets}(i),
it follows that
\[
 2|\Phi_N\cap A|
 =|\Phi_N\cap R|+o(|\Phi_N|)
 =\frac12|\Phi_N|+o(|\Phi_N|).
\]
Hence $d_\Phi(A)=1/4$.

Suppose, to the contrary, that $BC\cup CB\subseteq A$
for some infinite sets $B,C\subseteq G$.
Let $L=\langle r\rangle$. Since $LL=RR=L,$ $LR=RL=R,$ and $BC\subseteq A\subseteq R$, either $B\subseteq L$ and $C\subseteq R$, or $B\subseteq R$ and $C\subseteq L$. By symmetry, we may assume that $B\subseteq L$ and $C\subseteq R$. Let $r^ns\in C$. For every $r^m\in B$, we have $r^m(r^ns)=r^{m+n}s\in A,$ $(r^ns)r^m=r^{n-m}s\in A.$
Since $-n<m<n$, $B\subseteq\{r^m:m\in\Z,\ -n<m<n\}$,
contradicting the infinitude of $B$.
\end{proof}

\begin{remark}
Since every rotation has at most two conjugates and every
reflection has infinitely many conjugates, we have
$\FC(G)=\langle r\rangle$ and $[G:\FC(G)]=2$.
Thus, by Theorem~\ref{thm:density} and
Proposition~\ref{prop:dihedral}, Problem~\ref{prob:one-sided}
has an affirmative answer for $G$, whereas
Problem~\ref{prob:both} has a negative answer.
\end{remark}

\paragraph{Sharpness of the density-one hypothesis.}
The density-one hypothesis in Theorem~\ref{thm:density}(iv)
is best possible even for $G=\Z$. For $B\subseteq\Z$, let
$\FS(B)$ denote the set of all nonempty finite sums of
distinct elements of $B$. We adapt a classical construction
of Straus~\cite[Theorem~1.2]{BCRZ} to show that sets of
density arbitrarily close to one need not contain
$t+\FS(B)$ for any $t\in\Z$ and any infinite $B\subseteq\Z$.

For $N\in\N$, write $[N]=\{1,\ldots,N\}$. The upper and lower asymptotic densities of a set $A\subseteq\N$ are defined by
\[
 \overline{d}(A)=\limsup_{N\to\infty}\frac{|A\cap[N]|}{N},
 \qquad
 \underline{d}(A)=\liminf_{N\to\infty}\frac{|A\cap[N]|}{N},
\]
respectively. If $\overline{d}(A)=\underline{d}(A)$, we denote their common value by $d(A)$ and call it the \emph{asymptotic density} of $A$. Note that for the F{\o}lner sequence $\Phi=([N])_{N\geq1}$ in $\Z$, we have $\overline{d}(A)=\dens_\Phi(A)$ and $d(A)=d_\Phi(A)$ whenever
the latter exists.

The following example adapts a construction of
Straus~\cite[Theorem~1.2]{BCRZ}.
\begin{proposition}\label{prop:straus}
For every \(\varepsilon>0\), there is \(A\subseteq\N\) such that
\[
 \lim_{N\to\infty}\frac{|A\cap\{1,\ldots,N\}|}{N}>1-\varepsilon,
\]
but \(t+\FS(B)\not\subseteq A\) for every \(t\in\Z\) and every
infinite \(B\subseteq\Z\).
\end{proposition}

\begin{proof}
Choose a positive integer $q$ such that $2^{-q}<\varepsilon$
and enumerate $\Z=\{t_1,t_2,\ldots\}$. For each $j\geq1$, let
\[
 m_j=2^{j+q},\qquad R_j=m_j^2+|t_j|,\qquad
 D_j=\{n\in\N:n\geq R_j,\ n\equiv t_j\pmod{m_j}\}.
\]
Set $A=\N\setminus\bigcup_{j\geq1}D_j$ and
$A_J=\N\setminus\bigcup_{j=1}^{J}D_j$ for $J\geq0$, where $A_0=\mathbb N\setminus\varnothing=\mathbb N.$ Since $D_j$ is an arithmetic progression with common
difference $m_j$ and first term at least $m_j$, we have
$|D_j\cap[N]|\leq N/m_j$. It follows that
\[
 0\leq |A_J\cap[N]|-|A\cap[N]|
 \leq N\sum_{j>J}\frac1{m_j}
 =2^{-J-q}N.
\]
Since $m_j\mid m_J$ for all $1\leq j\leq J$, each $A_J$
is eventually periodic and hence has an asymptotic density.
It follows from the preceding estimate that
\[
 d(A_J)-2^{-J-q}\leq\underline{d}(A)
 \leq\overline{d}(A)\leq d(A_J).
\]
Thus $0\leq\overline{d}(A)-\underline{d}(A)\leq2^{-J-q}$.
Letting $J\to\infty$ shows that $d(A)$ exists.
Taking $J=0$ and recalling that $A_0=\N$, we obtain
$d(A)\geq1-2^{-q}>1-\varepsilon$.

As each $A_J$ is eventually periodic, its asymptotic density
exists. Thus
\[
 d(A_J)-2^{-J-q}\leq\underline{d}(A)
 \leq\overline{d}(A)\leq d(A_J).
\]
Letting $J\to\infty$ shows that $d(A)$ exists. Taking $J=0$
gives $d(A)\geq1-2^{-q}>1-\varepsilon$.

Suppose, to the contrary, that $t+\FS(B)\subseteq A$
for some $t\in\Z$ and some infinite $B\subseteq\Z$.
Since $t+B\subseteq A\subseteq\N$, we have $b\geq1-t$ for all
$b\in B$. Choose $j$ such that $t=t_j$. By the pigeonhole principle, there exists
$a\in\{0,\ldots,m_j-1\}$ such that
$|B\cap(a+m_j\Z)|=\infty$. Choose $b_1,\ldots,b_{m_j}\in B$
such that
\[
 R_j+|t_j|<b_1<\cdots<b_{m_j},
 \qquad b_1\equiv\cdots\equiv b_{m_j}\equiv a\pmod{m_j}.
\]
Let $s=\sum_{i=1}^{m_j}b_i\in\FS(B)$. Then
\[
 t_j+s\equiv t_j+m_ja\equiv t_j\pmod{m_j},
 \qquad t_j+s>R_j.
\]
Thus $t_j+s\in D_j\cap A=\varnothing$, a contradiction.
\end{proof}
Taking $\Phi_N=[N]$ in $\Z$, we see from
Proposition~\ref{prop:straus} that the density-one hypothesis
in Theorem~\ref{thm:density}(iv) is best possible, even if
translations are allowed.

\section{Concluding remarks}\label{sec:conclusion}

Kra et al.~\cite[Question~8.6]{KMRR} asked whether, for every
$k\geq2$, every set of positive upper density along a two-sided
F{\o}lner sequence in an amenable group contains a product
$B_1\cdots B_k$ of $k$ infinite sets.

We consider the one-sided analogue of this question.
By inversion, it suffices to consider left F{\o}lner sequences.
Let $H=\FC(G)$. If $[G:H]=\infty$, the set $U$ constructed
in Proposition~\ref{prop:exhaustive} contains no such product
for any $k\geq2$, since $B_2\cdots B_k$ contains a right
translate of $B_2$.

Suppose that $[G:H]<\infty$. If $\dens_\Phi(A)=1$, then
Theorem~\ref{thm:density}(iv) yields a proper sequence $x$
of pairwise commuting elements with $\FP(x)\subseteq A$.
Partitioning the terms of $x$ into $k$ infinite sets
$B_1,\ldots,B_k$, we obtain $B_1\cdots B_k\subseteq A$.

For $\dens_\Phi(A)>0$, Lemma~\ref{lem:cosets}(iii) yields
an element $r\in G$ and a F{\o}lner sequence $\Psi$ in $H$
such that $\dens_\Psi(r^{-1}A\cap H)>0$. Since $C_1\cdots C_k\subseteq r^{-1}A\cap H$, then
$(rC_1)C_2\cdots C_k\subseteq A$,
it suffices to consider countably infinite FC-groups.
For $k\geq3$, this case remains beyond the scope of our argument.

\section*{Acknowledgements}

The authors are supported by the National Natural Science Foundation of China (12471329, 12061059, 12571381), Henan Youth Talent Support Project (2026HYTP025).

\medskip
\noindent\textbf{AI-assisted preparation.} AI tools were used to assist in discussing proof strategies, grammar checking, language polishing, and improving the clarity of the exposition. The core ideas and overall proof strategy were developed by the authors. The authors take full responsibility for the accuracy and originality of the paper.

%For $N\in\N$, write $[N]=\{1,\ldots,N\}$. The \emph{upper}
%and \emph{lower asymptotic densities} of a set $A\subseteq\N$
%are defined by
%\[
 %\overline{d}(A)=\limsup_{N\to\infty}\frac{|A\cap[N]|}{N},
 %\qquad
 %\underline{d}(A)=\liminf_{N\to\infty}\frac{|A\cap[N]|}{N},
%\]
%respectively. If these coincide, their common value is called
%the \emph{asymptotic density} of $A$ and is denoted by $d(A)$.
%The \emph{upper Banach density} of $A$ is defined by
%\[
% d^*(A)=\lim_{N\to\infty}\sup_{M\in\Z_{\geq0}}
% \frac{|A\cap(M+[N])|}{N}.
%\]
%The limit exists by subadditivity of the maximal interval counts.

\end{document}